\documentclass[11pt]{article}
\usepackage{graphicx}
\usepackage[margin=0.5in]{geometry}
\usepackage{bm}
\usepackage{amsthm}
\usepackage{amscd}
\usepackage{amsbsy}
\usepackage{amsmath}
\usepackage{amsfonts}
\usepackage{amssymb}
\usepackage{calligra}
\usepackage{xcolor}
\usepackage{float}
\usepackage[T1]{fontenc}
\usepackage{multirow}
\usepackage{mathrsfs}
\usepackage{mathtools}
\usepackage{epstopdf}
\usepackage{psfrag}
\usepackage{subfigure}
\usepackage{booktabs}
\usepackage{listings}
\usepackage{longtable}
\usepackage{latexsym}
\usepackage{arydshln}
\usepackage{enumerate}
\usepackage{epsfig}
\usepackage{cite}
\usepackage{verbatim}
\usepackage{overpic}
\usepackage{abstract}
\allowdisplaybreaks[4]

\date{}
\title{On dynamical structures of the real Jacobian conjecture}
\author{Changjian Liu$^{\text{a}}$ and Yuzhou Tian$^{\text{b},}$\footnote{Corresponding author: Yuzhou Tian.}\\
	\it\footnotesize School of Mathematics (Zhuhai), Sun Yat-sen University, Zhuhai  519082, China$^{\text{a}}$,\\
	\it\footnotesize E-mail: liuchangj@mail.sysu.edu.cn\\
	\it\footnotesize School of Mathematics, Jinan University, Guangzhou 510632, China$^{\text{b}}$\\
	\it\footnotesize E-mail: tianyuzhou2016@163.com}

\newtheorem {theorem*}{Theorem}
\newtheorem {theorem} {Theorem}
\newtheorem{thm*}{Theorem}
\newtheorem{thm}{Theorem}

\newtheorem{example}{Example}

\newtheorem{proposition}{Proposition}
\newtheorem{lemma}{Lemma}
\newtheorem{corollary}{Corollary}
\newtheorem{remark}{Remark}

\newtheorem {open problem} {Open problem}

\numberwithin{equation}{section}

\usepackage[colorlinks,
            CJKbookmarks=true,
            linkcolor=blue,
            anchorcolor=red,
             urlcolor=blue,
            citecolor=blue
            ]{hyperref}

\begin{document}
\maketitle
\noindent {\bf Abstract} The $n$-dimensional real Jacobian conjecture, formulated
by  Randall in 1983, claims that if a polynomial map $F=\left(f_1,\ldots ,f_n\right):\mathbb{R}^n\rightarrow\mathbb{R}^n$ satisfying  $\det DF\left(\mathbf{x}\right)\neq0$ for all $\mathbf{x}\in\mathbb{R}^n$ is injective. However, Pinchuk gave a counterexample for the two-dimensional. Afterwards, Sabatini provided an essential dynamical tool to study the two-dimensional real Jacobian conjecture, that is, the dynamical condition of global injectivity. 

This paper is divided into two parts. Firstly, we introduce the generalized  Hamiltonian vector field to extend the Sabatini's result to the $n$-dimensional. Namely, $F$ is injective if and only if each energy level of the corresponding generalized  Hamiltonian vector field is a compact, connected, smooth hypersurface,  and it bounds a bounded open set containing the origin. Secondly, we investigate the counterexamples for the two-dimensional real Jacobian conjecture from the dynamical systems point of view.  The Pinchuk map  considered by Campbell  has at most two centers for its dynamical characteristics. We provide a new counterexample whose dynamical characteristics have $N$ centers for any given $N\in\mathbb{N}^+$. Moreover, we obtain a uniform upper bound on the number of centers for the family of all counterexamples of any given degree.


\smallskip

\noindent {\bf 2020 Math Subject Classification: } Primary 34C05.  Secondary 34D45.  Tertiary 14R15

\smallskip


\section{Introduction and main results}\label{se1}
It's a well known fact  that the smooth map
\begin{align}\label{eq48}
&F=\left(f_1,\ldots,f_n\right):\mathbb{R}^n\rightarrow\mathbb{R}^n
\end{align}
is a local diffeomorphism with $\det DF\left(\mathbf{x}\right)\neq0$ for all $\mathbf{x}=\left(x_1,\ldots,x_n\right)\in\mathbb{R}^n$, but it is not necessarily globally injective in $\mathbb{R}^n$. This leads to an interesting problem, how to guarantee that $F$ is a globally injective in $\mathbb{R}^n$,  see \cite{MR1940235,MR2096702} and the references cited therein. The smooth map  $F$ is  \emph{polynomial map} if its  each component is polynomial.  In algebraic geometry, scholars proposed the following  two famous  conjectures about polynomial map $F$.

\vspace{2ex}
\noindent{\bf Jacobian conjecture.} If $F=\left(f_1,\ldots ,f_n\right):\mathbb{C}^n\rightarrow\mathbb{C}^n$ is a polynomial map  such that  $\det DF\left(\mathbf{x}\right)$ is \emph{a constant different from zero} for all  $\mathbf{x}\in\mathbb{C}^n$, then $F$ is injective.
\vspace{2ex}

The Jacobian conjecture was posed by Keller \cite{MR1550818}, and  was collected by Smale's problem as one of the 18 great mathematical problems, see \cite{MR1631413}. In  2026, Alp\"{o}ge found a counterexample to the three-dimensional Jacobian conjecture with the assistance of the AI system Claude Fable 5, see \cite{JCC}. This implies that the Jacobian conjecture is false in every dimension $n\geq3$, while the two-dimensional Jacobian conjecture remains open. For more details about Jacobian conjecture, we refer to the book \cite{MR1790619} and survey \cite{MR663785}, etc.

In 1983, another related conjecture was stated by Randall \cite{MR713265} in \emph{Euclidean space}  $\mathbb{R}^n$, that is,

\vspace{2ex}
\noindent{\bf Real Jacobian conjecture.} If $F=\left(f_1,\ldots ,f_n\right):\mathbb{R}^n\rightarrow\mathbb{R}^n$ is a polynomial map  such that  $\det DF\left(\mathbf{x}\right)\neq0$ for all $\mathbf{x}\in\mathbb{R}^n$, then $F$ is injective.
\vspace{2ex}

The real Jacobian conjecture has close connection with Jacobian conjecture: if $F=\left(f_1,\ldots ,f_n\right):\mathbb{C}^n\rightarrow\mathbb{C}^n$ is a polynomial map  such that  $\det DF\left(\mathbf{x}\right)$ is a constant different from zero for all  $\mathbf{x}\in\mathbb{C}^n$, then $\widetilde{F}=\left(\text{Re}f_1,\text{Im}f_1,\ldots,\text{Re} f_n,\text{Im}f_n\right):\mathbb{R}^{2n}\rightarrow \mathbb{R}^{2n}$ is a polynomial map and $\det D\widetilde{F}\left(\mathbf{x}\right)=\big|\det DF\left(\mathbf{x}\right)\big|^2$ is a constant different from zero, see \cite{MR1790619}. This connection tells us that \emph{if the $2n$-dimensional real Jacobian conjecture holds, then
the $n$-dimensional Jacobian conjecture holds.} However, the two-dimensional  real Jacobian conjecture was shown to be false by  Pinchuk \cite{MR1292168}. After Pinchuck's find,
an appealing problem widely spreaded in the mathematical community, that is, to probe additional conditions such that the real Jacobian conjecture is correct.  It can be regard as a \emph{direct problem of the real Jacobian conjecture}. The investigation of direct problem promotes the polynomial automorphisms  and  gains  lots of  valuable information available on the Jacobian conjecture.

From now on, we concentrate our attention on the real Jacobian conjecture. There are rich works on the two-dimensional  real Jacobian conjecture (i.e., $F=\left(f,g\right)$). In \cite{MR1839866,MR2552779,MR3514314,MR4790909}, their results	indicated that if $\text{deg}\;f\leq5$, independent of $\text{deg}\;g$, then the two-dimensional  real Jacobian conjecture is true.  The following elegant global dynamical condition, due to Sabatini \cite{MR1636592},
plays a significant role in applications of the dynamical systems  method to study the two-dimensional  real Jacobian conjecture.

  \begin{thm}\label{sa}{\rm (Sabatini's theorem, see \cite{MR1636592})}
 	Assume that the polynomial map $F=\left(f,g\right):\mathbb{R}^2\rightarrow \mathbb{R}^2$ satisfies  $F\left(0,0\right)=\left(0,0\right)$ and $\det DF\left(x,y\right)\neq0$ for all $\left(x,y\right)\in\mathbb{R}^2$.  Then the following statements are equivalent.
 	\begin{itemize}
 		\item [\emph{(i)}] The origin is a global center for the Hamiltonian vector field
 		\begin{align}\label{eq49}
 			&\mathcal{X}\triangleq \left(-ff_y-gg_y,ff_x+gg_x\right).
 		\end{align}
 		\item [\emph{(ii)}] $F$ is a global diffeomorphism of the plane onto itself.
 	\end{itemize}
 \end{thm}
 \noindent Note that Sabatini's Theorem also hlods for $C^2$ maps, see \cite{Braun2017On}. During the last ten years, Sabatini's Theorem was applied successfully to investigate the two-dimensional  real Jacobian conjecture, see for example \cite{MR4776971,MR5094156,MR5081757,MR5034717,MR5006310,MR4954347,MR4349421,MR4219338,vall2022,MR4213674,MR3443401,MR3980031,MR3866202,MR3448779,tian2021necessary}. These papers show the real power of the qualitative theory of dynamical systems in a study of the two-dimensional  real Jacobian conjecture.  

For the $n$-dimensional real Jacobian conjecture,  there are only few results related with it. With the help of the algebraic skills, Cima et al. in \cite{MR1362759,cima1995global}  and Liu et al. in \cite{LiuTian} proved some sufficient  conditions  for $n$-dimensional real Jacobian conjecture. Up to now, nobody knows whether there exists a high dimension version of Sabatini's Theorem, that is,

\vspace{2ex}
\noindent{\bf Question 1.} \emph{How to generalize Theorem \ref{sa} from $\mathbb{R}^2$ to $\mathbb{R}^n$?}
\vspace{2ex}

For generic $n$, 	we need to construct a suitable vector field coming from the polynomial map $F$. Notice that system \eqref{eq49} is a Hamiltonian vector field with the Hamiltonian $H(x, y)=\left(f^2+g^2\right)/2$. When $n$ is even, that is, $n=2m$, it's natural to define the following Hamiltonian vector field
\begin{align}\label{eq1}
 	&\mathcal{X}_H=\left(
 	\begin{array}{cc}
 		\mathbf{0}&-E_m\\
 		E_m&\mathbf{0}\\
 	\end{array}
 	\right)
 	\nabla H\left(\mathbf{x}\right)
 \end{align}
 with Hamiltonian
 \begin{align}\label{eq2}
 	&H=
 		\dfrac{\parallel F\left(\bf{x}\right)\parallel_2^2}{2}=\dfrac{1}{2}\sum\limits_{i=1}^{2m}f_i^2,
 \end{align}
where $\nabla H\left(\mathbf{x}\right)=\left(\partial_{x_1}H,\ldots, \partial_{x_{2m}}H\right)^T$, $\parallel\cdot\parallel_2$ is Euclid norm and $E_m$ is the $m$th order unit matrix. But $n$ is odd, that is, $n=2m+1$, $m\geq 1$, the above method is invalid. Thus we introduce the generalized  Hamiltonian system.

Let $H(\mathbf x)$ be a smooth function and  $J(\mathbf x)$ be a $n$th order matrix function on  $\mathbb{R}^n$ with $\mathbf{x}=\left(x_1, \cdots, x_n\right) \in\mathbb{R}^n$. Consider the following system
\begin{equation}\label{gham}
\frac{\mathrm d\mathbf x}{\mathrm d t}=J(\mathbf x) \nabla H(\mathbf x)
\end{equation}
with $ \nabla H(\mathbf x)=(\partial_{x_1}H, \cdots, \partial_{x_n}H)^T$.  System \eqref{gham} is called a generalized  Hamiltonian system
 if  $J(\mathbf x)= (J_{ij}(\mathbf x))_{n\times n}$ satisfies the following two conditions:
 \vspace{1ex}

 (c1)  $J_{ij}(\mathbf x)=-J_{ji}(\mathbf x)$, $1\leq i, j\leq n$;
\vspace{1ex}

 (c2) $\sum_{l=1}^{n}\left(J_{il}(\mathbf x)\frac{\partial J_{jk}(\mathbf x)}{\partial x_l}+J_{jl}(\mathbf x)\frac{\partial J_{ki}(\mathbf x)}{\partial x_l}+J_{kl}(\mathbf x)\frac{\partial J_{ij}(\mathbf x)}{\partial x_l}\right)=0,$
 $1\leq i, j, k\leq n$.
 
 \vspace{1ex}
\noindent Clearly, if $J(\mathbf x)=J$ is a constant matrix, then system \eqref{gham} is a  generalized  Hamiltonian vector field if and only if $J+J^T=\mathbf{0}_{n\times n}$. It is easy to check
 that system \eqref{eq1} is a special generalized  Hamiltonian vector field.

  For generic $n$, the map ${F}\left(\mathbf{x}\right)=\left(f_1,\ldots,f_{n}\right):\mathbb{R}^{n}\rightarrow \mathbb{R}^{n}$ can
induce a generalized  Hamiltonian vector field
   \begin{align}\label{eq1odd}
 	&\mathcal{X}_H\triangleq  J \nabla H(\mathbf x),
 \end{align}
where
 \begin{align}\label{eq2odd}
	&H=
	\dfrac{\parallel F\left(\bf{x}\right)\parallel_2^2}{2}.
\end{align}
Here $J$ can be arbitrary $n$th order matrix satisfying   $J+J^T=\mathbf{0}_{n\times n}$.

Now we can  extend the Sabatini's Theorem to $\mathbb{R}^n$ as follows.
 \begin{theorem}\label{th1}
 	Assume that the polynomial map $F=\left(f_1,\ldots,f_n\right):\mathbb{R}^n\rightarrow \mathbb{R}^n$ satisfies  $F\left(\mathbf{0}\right)=\mathbf{0}$ and $\det DF\left(\mathbf{x}\right)\neq0$ for all $\mathbf{x}\in\mathbb{R}^n$.
 Let $\mathcal{X}_H$ be the generalized Hamiltonian vector field defined by \eqref{eq1odd}
  and $\psi\left(t,p\right)$ be  the flow generated by $\mathcal{X}_H$ passing through the regular point $p\in\mathbb{R}^{n}$ for $t\in\mathbb{R}$.  The following statements are equivalent.
 	\begin{itemize}
 		\item [\emph{(i)}] The map $F$ is injective.
 			\item [\emph{(ii)}] For positive $h$, $H^{-1}\left\{h\right\}\triangleq \{\mathbf{x} | H(\mathbf{x})=h\} $ is a compact, connected, smooth hypersurface, and it bounds a bounded open set containing the origin. And any flow $\psi\left(t,p\right)$ for $t\in\mathbb{R}$ is located at some level hypersurface $H^{-1}\left\{h\right\}$.
 	\end{itemize}
 \end{theorem}

The \emph{inverse problem} of real Jacobian conjecture is to construct counterexamples. The first progress of inverse problem was started by
 Pinchuk \cite{MR1292168}  who  provided counterexamples for the two-dimensional real Jacobian conjecture, that is, Pinchuk map. Let $t=xy-1$, $p=t\left(xt+1\right)$ and $q=\left(xt+1\right)^2\left(t^2+y\right)$.  The polynomial map $F=\left(f,g\right):\mathbb{R}^2\rightarrow \mathbb{R}^2$ is a \emph{Pinchuk map} if $f=p+q$ and $g=-t^2-6tp\left(p+1\right)-u\left(p,q\right)$, where $u$ is a polynomial  in the variables $p$ and $q$ such that $\det DF=t^2+\left(t+\left(13+15p\right)q\right)^2+q^2$. The Pinchuk map is non-injective, see \cite{MR1292168}  for more details. In the meantime, the counterexamples of the two-dimensional real Jacobian conjecture been studied
 extensively, see  \cite{MR1370846,MR1398095,MR2727990,MR1415480}, etc.
In \cite{MR1370846}, Peretz proved that the Pinchuk map as a special form  belongs to the ring $\mathbb{R}\left[y,xy,x^2y-x\right]\times\mathbb{R}\left[y,xy,x^2y-x\right]$, and if  $F\in\mathbb{R}\left[y,xy,x^2y-x\right]\times\mathbb{R}\left[y,xy,x^2y-x\right]$ and $\det DF\neq0$ for all $\left(x,y\right)\in\mathbb{R}^2$, then $F$ is non-injective.  In \cite{MR1790619,MR2727990}, the authors considered the following Pinchuk map
 \begin{align}\label{eq60}
 	&\mathcal{P}=\left(f,g\right)=\left(p+q,-t^2-6tp\left(p+1\right)-u\left(p,q\right)\right)
 \end{align}
 with $$u\left(p,q\right)=170pq+91p^2+195p^2q+69p^3+75p^3q+\frac{75}{4}p^4.$$
Obviously, the polynomial map $\mathcal{F}=\mathcal{P}-\left(a,b\right)$ is also a counterexample for all $\left(a,b\right)\in\mathbb{R}^2$.  From the dynamical systems point of view, the Hamiltonian vector field \eqref{eq49} of $\mathcal{F}=\mathcal{P}-\left(a,b\right)$ has at most two centers, which will be proved in Lemma \ref{le5} and Lemma \ref{pr-1}. In \cite{MR3866202}, the authors  tried to understand the Pinchuk's counterexample and  gave the phase portrait of the Hamiltonian vector field  associated to a Pinchuk map.  Our second result generalizes the results in  \cite{MR3866202}. Concretely, we show that there exists a new counterexample such that its associated Hamiltonian vector field \eqref{eq49} has $N$ centers for any given $N\in\mathbb{N}^+$. 

\begin{theorem}\label{th22}
	Given $N\in\mathbb{N}^+$, there exists a non-injective  polynomial map $F$ satisfying $\det DF\left(x,y\right)\neq0$ for all $\left(x,y\right)\in\mathbb{R}^2$ such that  the Hamiltonian vector field \eqref{eq49} of $F$ has $N$ centers.
\end{theorem}

The \emph{degree} $d$ of the polynomial map $F=\left(f,g\right)$ is the maximum of the degrees of the polynomials $f$ and $g$. Let $\mathcal{S}_d$ denote the set of all counterexamples to the two-dimensional real Jacobian conjecture of degree $d$. Inspired by Hilbert's 16th problem and \cite{MR1251858}, a natural question arises as follows.

\vspace{2ex}
\noindent{\bf Question 2.} \emph{If $\mathcal{S}_d\neq\varnothing$, then find the  best upper bound of the number of centers of the Hamiltonian vector field \eqref{eq49} of any polynomial map of  $\mathcal{S}_d$.}
\vspace{2ex}

The following result establishes an upper bound but does not assert that the bound is attained.
\begin{theorem}\label{th23}
Let $\mathcal{N}_d$ be the best upper bound of Question 2. If $\mathcal{S}_d\neq\varnothing$, then
\[\mathcal{N}_d\leq d-1.\]
\end{theorem}

The structure of this paper is as follows.  In Section \ref{se3}, we will present some basic properties of the generalized Hamiltonian vector field \eqref{eq1odd}, and complete the proof of Theorem \ref{th1}. In Section \ref{se4}, we investigate the counterexamples for the two-dimensional real Jacobian conjecture from the dynamical systems point of view.  Using the composite mapping, we prove Theorem \ref{th22} in Subsection \ref{se41}. In Subsection \ref{se42}, the proof of Theorem \ref{th23} employs the Poincar\'e index and real polynomial zero counting.


\section{ Dynamical condition in $\mathbb{R}^n$}\label{se3}
In this section, we  devote to prove Theorem \ref{th1}.

\begin{lemma}\label{le1}
Assume that the polynomial map $F=\left(f_1,\ldots,f_n\right):\mathbb{R}^n\rightarrow \mathbb{R}^n$ satisfies  $F\left(\mathbf{0}\right)=\mathbf{0}$ and $\det DF\left(\mathbf{x}\right)\neq0$ for all $\mathbf{x}\in\mathbb{R}^n$.
Let $H=\parallel F\left(\bf{x}\right)\parallel_2^2/2$. Then $\nabla H(\mathbf{x})=\mathbf{0}$ if and only if ${F}\left(\mathbf{x}\right)=\mathbf{0}$.
\end{lemma}
\begin{proof}
By direct calculation, we have
\begin{align}\label{eq3}
& \nabla H(\mathbf{x})=\left(
\begin{array}{c}
\partial_{x_1}H\\
			\vdots\\
\partial_{x_n}H\\
\end{array}
\right)=
 D{F}
 \left(
\begin{array}{c}
	f_1\\
	\vdots\\
	f_n\\
\end{array}
\right)=DF^T\cdot F.
\end{align}
Since $\det DF\left(\mathbf{x}\right)\neq0$ , $\nabla H(\mathbf{x})=\bf{0}$ if and only if  ${F}\left(\mathbf{x}\right)=\mathbf{0}$.
\end{proof}

\begin{remark}
When $J$ is invertible, $\mathbf x$ is a singular point  of system \eqref{eq1odd} if and only if $\nabla H(\mathbf{x})=\mathbf{0}$. In this case, $\mathbf x$ is a singular point  of system \eqref{eq1odd}  if and only if  ${F}\left(\mathbf{x}\right)=\mathbf{0}$. Specially, when $n$ is even, we choice $J$ such that 
 system \eqref{eq1odd} becomes classic Hamiltonian system \eqref{eq1}. Then all the singular points of system \eqref{eq1odd} satisfy ${F}\left(\mathbf{x}\right)=\mathbf{0}$. 
But $n$ is odd, it is very different. Notice that $J+J^T=0$. Hence, $\det J=(-1)^n \det J^T=- \det J^T$.  Since $\det J=\det J^T$, $J$ is always non-invertible and  system \eqref{eq1odd} can have other singular points. For example, we take $n=3$, $F\left(\mathbf{x}\right)=\left(x_1,x_2,x_3\right)$ and 
$$J=\left(
\begin{array}{ccc}
0 &1& 0\\
-1 &0&1\\
0&-1&0 \\
\end{array}
\right).$$ 
Then all the singular points of  system \eqref{eq1odd} are located on the straight line $x_2=0, x_1=x_3$, which do not always satisfy ${F}\left(\mathbf{x}\right)=\mathbf{0}$. 
\end{remark}

\begin{corollary}
Assume that the polynomial map $F=\left(f_1,\ldots,f_n\right):\mathbb{R}^n\rightarrow \mathbb{R}^n$ satisfies  $F\left(\mathbf{0}\right)=\mathbf{0}$ and $\det DF\left(\mathbf{x}\right)\neq0$ for all $\mathbf{x}\in\mathbb{R}^n$.
Let $H=\parallel F\left(\bf{x}\right)\parallel_2^2/2$. Then $H^{-1}(h)$ is a smooth hypersurface for any $h>0$.
\end{corollary}
\begin{proof} 
Let $\mathbf x^*=(x_1^*, x_2^*, \cdots, x_n^*)\in H^{-1}\left(h\right)$ with $h>0$. Then $F\left(\mathbf x^*\right)\neq\bf{0}$. By Lemma \ref{le1}, we have $\nabla H(\mathbf{x}^*)\neq\bf{0}$. Without 
loss of generality, we suppose that $\partial_{x_1}H(\mathbf x^*)\not=0$. By implicit function theorem, the 
hypersurface $\{H(\mathbf{x})=h\}$ can be presented by a $C^1$ function $x_1=x_1(x_2, \cdots, x_n)$ in a neighbourhood of $\mathbf{x}^*$. Since 
$\mathbf{x}^*$ is arbitrary, $H^{-1}(h)$ is smooth hypersurface.
\end{proof}

In the nonlinear functional analysis, the following result is well known, see \cite{MR3319979,MR787404}.
 \begin{theorem}\label{th3}{\rm (Hadamard's theorem, see \cite{MR3319979,MR787404})}
	Assume that the $C^1$ map $F=\left(f_1,\ldots,f_n\right):\mathbb{R}^n\rightarrow \mathbb{R}^n$ satisfies  $F\left(\mathbf{0}\right)=\mathbf{0}$ and $\det DF\left(\mathbf{x}\right)\neq0$ for all $\mathbf{x}\in\mathbb{R}^n$.  Define  a norm   $\parallel\cdot\parallel$ in Euclidean space  $\mathbb{R}^n$. Then $F$ is a $C^1$ global diffeomorphism of $\mathbb{R}^n$
	onto $\mathbb{R}^n$ if and only if
	\begin{align}\label{eq-47}
		&\lim_{\parallel \mathbf{x}\parallel\rightarrow\infty}\parallel F\left(\mathbf{x}\right)\parallel=\infty.
	\end{align}
\end{theorem}

\begin{remark}
If $F=\left(f_1,\ldots ,f_n\right):\mathbb{R}^n\rightarrow\mathbb{R}^n$ is a polynomial map  such that  $\det DF\left(\mathbf{x}\right)\neq0$ for all $\mathbf{x}\in\mathbb{R}^n$, then $F$ is injective if and only if $\lim_{\parallel \mathbf{x}\parallel\rightarrow\infty}\parallel F\left(\mathbf{x}\right)\parallel=\infty$, see \cite{MR140516}.
\end{remark}

We now prove Theorem \ref{th1}.
\begin{proof}[\bf{Proof of Theorem \ref{th1}}]
	For each $r\geq0$, let closed ball 
 $$B_{r}\triangleq\left\{\mathbf{x} \big|\ \parallel\mathbf{x}\parallel_2   \leq r \right\}.$$
and hypersphere $\mathbb{S}_r^{n-1}=\partial B_r$.

Firstly, we show that (i) $\Rightarrow$ (ii).

If  $\mathbf{p}_0\in H^{-1}\left\{h\right\}$ with $h>0$,  then $F\left(\mathbf{p}_0\right)\in \mathbb{S}_{\sqrt{2h}}^{n-1}$, that is,
$$F: H^{-1}\left\{h\right\} \rightarrow \mathbb{S}_{\sqrt{2h}}^{n-1}.$$
Since the polynomial map $F$ is injective, by \cite{MR140516}, $F$ is a diffeomorphism onto $\mathbb{R}^n$. So, $H^{-1}\left\{h\right\} = F^{-1}\left(\mathbb{S}_{\sqrt{2h}}^{n-1}\right)$. This implies that the energy level $H^{-1}\left\{h\right\}$ is topological the  hypersphere $\mathbb{S}_{\sqrt{2h}}$.  Therefore, the energy level $H^{-1}\left\{h\right\}$ is a compact, connected and smooth hypersurface, which contains the origin.

It is easy to check that $H$ is a first integral of system \eqref{eq1odd}. Thereby, any flow $\psi\left(t,p\right)$ is located at some level set $H^{-1}\left\{h\right\}$. By the continuation theorem for ordinary differential equations, $\psi\left(t,p\right)$ has a maximal interval $t\in\left(-\infty,+\infty\right)$.

The following two claims will finish the proof of $\text{(ii)}\Rightarrow\text{(i)}$.

{\bf Claim 1.} \emph{For $h>0$, $D_H(h)\triangleq \{\mathbf{x} | \; H(\mathbf{x})\leq h\}$ is a  bounded domain in $\mathbb R^n$.}

Since $H^{-1}(h)$ is a compact, there exists $r>0$ such that $H^{-1}(h)\subset B_r$. Then, the function $\widetilde{H}=H\left(\mathbf{x}\right)-h\neq0$ on
$\mathbb{R}^n\setminus B_r$. Since $\mathbb{R}^n\setminus B_r$ is connected, $\widetilde{H}$ does not change sign on $\mathbb{R}^n\setminus B_r$.

Let $\mathbf{e}=(1,0,\ldots,0)$. Since 
\[\frac{d F\left(t\mathbf{e}\right)}{dt}=DF\left(t\mathbf{e}\right)\mathbf{e}\neq \mathbf{0},\]
at least one component of $F\left(t\mathbf{e}\right)$  is polynomial in $t$. It follows that
$
H(t\mathbf{e})=\tfrac12\|F(t\mathbf{e})\|_2^2\to+\infty\;\text{as }t\to+\infty$. This means that $\widetilde{H}>0$ on $\mathbb{R}^n\setminus B_r$. We have 
$D_H(h)\subset B_r$, which is a bounded. 

{\bf Claim 2.}   \emph{$H(\mathbf{x})\rightarrow +\infty$ as $\parallel\mathbf{x}\parallel_2\rightarrow +\infty$.
}

For every $M>0$, $D_H(M)$ is a  bounded domain in $\mathbb R^n$.  Then there exists $\delta>0$ such that
$$\delta>\max\limits_{\mathbf{x}\in D_H(M)}\parallel \mathbf{x}\parallel_2.$$
Furthemore, we have that for any $M>0$, there exists $\delta>0$ such that if $\mathbf{x}\in\mathbb{R}^n\setminus B_\delta$, then $H\left(\mathbf{x}\right)>M$, which means that $H\left(\mathbf{x}\right)\rightarrow\infty$ as $\parallel\mathbf{x}\parallel_2\rightarrow\infty$.

By Theorem \ref{th3}, the proof ends.
%
%
%
\end{proof}

Theorem \ref{th1}  establishes the dynamical conditions of the $n$-dimensional real Jacobian conjecture from the different view points. These dynamical conditions  allow us to use the dynamical systems  techniques to study the $n$-dimensional real Jacobian conjecture in later works. Theorem \ref{th1} does not involve the dynamic behavior of the orbits for vector field \eqref{eq1odd}. The next example shows that the orbits on the energy level $H^{-1}\left\{h\right\}$ can be complicated. 
\begin{example}\label{ex1}
	\emph{
		Let $n=4$ and $F\left(\mathbf{x}\right)=\left(x_1, \lambda x_2, x_3, \lambda x_4\right)$ with non-zero real constant $\lambda$. Then
		$$H=\frac{x_1^2+x_3^2+\lambda^2 x_2^2+\lambda^2 x_4^2}{2}$$
		and
		$$\mathcal{X}_H=(-x_3, -\lambda^2 x_4, x_1, \lambda^2 x_2).$$
		Notice that $x_1^2+x_3^2$ and $x_2^2+x_4^2$ are both first integrals of $\mathcal{X}_H$. Doing the change of variables $x_1=r_1\cos \theta_1, x_3=r_1\sin \theta_1, x_2=r_2\cos \theta_2, x_4=r_2\sin \theta_2$, we obtain $\dot r_1=\dot r_2=0$, $\dot  \theta_1=1, \dot  \theta_2=\lambda^2$. When $\lambda^2$ is rational and $r_1r_2>0$,  all the orbits except the singular points are period orbits. When
		$\lambda^2$ is irrational and $r_1r_2>0$,  all the orbits except the singular points become quasi-period orbits. }
\end{example}

 \section{Dynamical of counterexamples}\label{se4}
\subsection{Proof of Theorem \ref{th22}}\label{se41}
 The properties of Pinchuk map  $\mathcal{P}$ given in \eqref{eq60} are characterized
by the following lemma, see \cite{MR1415480}.
\begin{lemma}\label{le5}{\rm (see \cite{MR1415480})}
Consider the Pinchuk map  $\mathcal{P}$ given in \eqref{eq60}. Let
$$\Gamma\triangleq\Gamma\left(s\right)=\left(s^2-1,-75s^5+\frac{345}{4}s^4-29s^3+\frac{117}{2}s^2-\frac{163}{4}\right)$$ with $s\in\mathbb{R}$. Then the following statements hold.
	\begin{itemize}
	\item [\emph{(i)}] If $\left(a,b\right)\in\left\{\left(0,0\right),\left(-1,-163/4\right)\right\}$, then $\left(a,b\right)$ has no inverse image under $\mathcal{P}$.
	\item [\emph{(ii)}]  If $\left(a,b\right)\in	\Gamma\left(s\right)\setminus\left\{\left(0,0\right),\left(-1,-163/4\right)\right\}$, then $\left(a,b\right)$  has exactly one inverse image under $\mathcal{P}$.
	\item [\emph{(iii)}] If $\left(a,b\right)\in\mathbb{R}^2\setminus\Gamma\left(s\right)$, then $\left(a,b\right)$ has two inverse images under $\mathcal{P}$.
\end{itemize}
\end{lemma}

 The next result can be found in many papers, for example \cite{MR3448779,MR4219338,MR4349421}.
 \begin{lemma}\label{pr-1}{\rm (see \cite{MR3448779,MR4219338,MR4349421})}
 	Assume that the polynomial map  $F=\left(f\left(x,y\right),g\left(x,y\right)\right):\mathbb{R}^2\rightarrow \mathbb{R}^2$ satisfies $\det DF\left(x,y\right)\neq0$ for all $\left(x,y\right)\in\mathbb{R}^2$. Then $q$ is a singular point of the Hamiltonian vector field
 	\begin{align}\label{eq63}
 		&\mathcal{X}=\left(-ff_y-gg_y,ff_x+gg_x\right)
 	\end{align}
 	if and only if $F\left(q\right)=\left(0,0\right)$. Moreover, this singular point $q$ is a center of vector field \eqref{eq63}.
 \end{lemma}

This lemma implies that the number of centers of the vector field \eqref{eq63} is determined by the number of zeros of $F$.

\begin{lemma}\label{le6}
Let $E=\left\{p_1,\ldots,p_m\right\}\subset \mathbb{R}^2$ be a point set with $m\geq1$. Then there exist two invertible affine maps $\eta_1,\eta_2:\mathbb{R}^2\rightarrow\mathbb{R}^2$ such that 
	\begin{itemize}
	\item [\emph{(i)}] $\eta_1\left(E\right)\cap \Gamma=\varnothing$;
	\item [\emph{(ii)}] $\eta_2\left(p_1\right)=a_*:=\Gamma\left(-1\right)=\left(0,208\right)$ and $\eta_2\left(p_j\right)\not\in\Gamma$ for $j=2,\dots,m$.
	\end{itemize}
\end{lemma}

\begin{proof}
Let the line $l$ be $Ax+By+C=0$ with $A^2+B^2\neq0$. The intersection points of the line $l$ and the curve $\Gamma$ are given by 
\begin{equation}\label{eq66}
A\left(s^2-1\right)+B\left(-75s^5+\frac{345}{4}s^4-29s^3+\frac{117}{2}s^2-\frac{163}{4}\right)+C=0.
\end{equation}
Since $A^2+B^2\neq0$,  equation \eqref{eq66}  is a polynomial of degree at most $5$ in $s$ and is never identically zero. 
Thus, the line $l$ and the curve $\Gamma$ have finite intersection points.

Let $a_*=\Gamma\left(-1\right)=\left(0,208\right)$ and $b_*=\left(-2,0\right)$. Then, $b_*\not\in \Gamma$. Let us  consider
\[
\eta_{a,\tau}(z)=a+\tau(z-p_1)
\] 
with $\tau\in \mathbb{R}\setminus \{0\}$ and $a\in\{a_*,b_*\}$. 
For each $j\geq2$, we get a line $l_j: \eta_{a,\tau}(p_j)=a+\tau(p_j-p_1)$. Thus, there exist finitely many values of  \(\tau\) such that the line $l_j$ intersects the curve $\Gamma$. Since the set $E$ is finite, there are finitely many values of $\tau$ 
such that the line $l_j$ intersects the curve $\Gamma$ for every $j\geq2$. Thereby, we can choose a value of $\tilde \tau$ 
such that the line $l_j$ does not intersect the curve $\Gamma$ for every $j\geq2$. We take $\eta_1=\eta_{b_*,\tilde \tau}(z)$ and $\eta_2=\eta_{a_*,\tilde \tau}(z)$. This lemma holds.
\end{proof}

\begin{lemma}\label{le7}
	Assume that the polynomial map  $F=\left(f\left(x,y\right),g\left(x,y\right)\right):\mathbb{R}^2\rightarrow \mathbb{R}^2$ satisfies $\det DF\left(x,y\right)\neq0$ for all $\left(x,y\right)\in\mathbb{R}^2$ and $\# F^{-1}\left(\mathbf{0}\right)=m\geq1$, where $\#$ denotes the cardinality of a set. Then the polynomial maps $G_1=F\circ\eta_1^{-1}\circ\mathcal{P}$ and $G_2=F\circ\eta_2^{-1}\circ\mathcal{P}$ are non-injective, where invertible affine maps $\eta_1$ and $\eta_2$ are given by Lemma \ref{le6}. Moreover, $ \#G_1^{-1}\left(\bf 0\right)=2m$ and $ \#G_2^{-1}\left(\bf0\right)=2m-1$.
\end{lemma}

\begin{proof}
Since $\det DF\neq0$, $\det D\mathcal{P}\neq0$ and $\det D\eta_j^{-1}\neq0$ for $j=1,2$, we get $\det DG_j=\det DF \det D\eta_j^{-1} \det D\mathcal{P}\neq0$ for $j=1,2$. Since the Pinchuk map $\mathcal{P}$ is non-injective, the polynomial maps $G_1=F\circ\eta_1^{-1}\circ\mathcal{P}$ and $G_2=F\circ\eta_2^{-1}\circ\mathcal{P}$ are non-injective.

Let $E=F^{-1}\left(\mathbf{0}\right)$. Then,
\[G_j^{-1}\left(\bf 0\right)=\bigcup_{\mathbf{z}\in E}\mathcal{P}^{-1}\left(\eta_j\left(\mathbf{z}\right)\right)\;\text{with}\;  \text{and} \;j=1,2.\]
 
Since $\eta_1 \left(E\right)\cap \Gamma=\varnothing$, by Lemma \ref{le5},  the map $\mathcal{P}^{-1}\left(\eta_1\left(\mathbf{z}\right)\right)$ has two preimages for each $\mathbf{z}\in E$. Thus,  $ \#G_1^{-1}\left(\bf 0\right)=2\#E=2m$. Since $\eta_2 \left(p_1\right)= \left(0,208\right)\in \Gamma$ and $\eta_2 \left(E\setminus\{p_1\}\right)\cap\Gamma=\varnothing$, by Lemma \ref{le5}, $\mathcal{P}^{-1}\left(\eta_2\left(p_1\right)\right)$ has exactly one inverse image and  $\mathcal{P}^{-1}\left(\eta_2\left(\mathbf{z}\right)\right)$ has two preimages for each $\mathbf{z}\in E\setminus \{p_1\}$.
So, $ \#G_2^{-1}\left(\bf 0\right)=1+2\left(m-1\right)=2m-1$. The proof ends.
\end{proof}

\begin{proof}[\bf{Proof of Theorem \ref{th22}}]

We proceed by induction on $N\in\mathbb{N}^+$.  For $N=1$ and $N=2$,  we take $F=\mathcal{P}-a_*$ and $F=\mathcal{P}-b_*$, respectively, where $a_*=\left(0,208\right)\in \Gamma$ and $b_*=\left(-2,0\right)\not\in\Gamma$. By Lemma \ref{le5}, Theorem \ref{th22} is trivial for $N=1$ and $N=2$.

Assume that Theorem \ref{th22}  is correct for all positive integers less than $N$ with $N\geq3$. Then, $N=2m$ or $N=2m-1$ with $m\in\mathbb{N}^+$.  Since $m<N$, by the
induction hypothesis, there exists a non-injective  polynomial map $F$ satisfying $\det DF\left(x,y\right)\neq0$ for all $\left(x,y\right)\in\mathbb{R}^2$ such that  the Hamiltonian vector field \eqref{eq49} of $F$ has $m$ centers, that is, $\# F^{-1}\left(\mathbf{0}\right)=m$. For $N=2m$, we take the polynomial map $G_1$ given in Lemma \ref{le7}, which satisfies the conclusion of Theorem \ref{th22}. For $N=2m-1$, we consider the polynomial map $G_2$ from Lemma \ref{le7}, which fulfills Theorem \ref{th22}.

This ends the proof of Theorem \ref{th22}.
\end{proof}

\subsection{Proof of Theorem \ref{th23}}\label{se42}

Let $p$ be an isolated singular point of $X$. If $X$ has no singular point on simple closed curve $C$ and  $C$ surrounds only the singular point $p$, then $i_X\left(C\right)$ is called \emph{the index of the singular point $p$ for $X$}, denoted by $i_X\left(p\right)$. This definition does not depend on the simple closed curve $C$ chosen, see Chapter 6 of \cite{MR2256001} for more details.

Let $D\subset\mathbb{R}^2$  be a closed bounded region. Consider a family of continuous vector fields $X\left(x,y,\mu\right)$, which depends continuously on a parameter $\mu$, that is, a continuous mapping
\begin{align*}
	&X\left(x,y,\mu\right):\partial D\times\left[0,1\right]\rightarrow \mathbb{R}^2,
\end{align*}
with $X\left(x,y,0\right)=X_0\left(x,y\right)$ and $X\left(x,y,1\right)=X_1\left(x,y\right)$. We say that $X\left(x,y,\mu\right)$ is a \emph{continuous deformation} from $X_0\left(x,y\right)$ to $X_1\left(x,y\right)$. The vector fields $X_0\left(x,y\right)$ and $X_1\left(x,y\right)$ are called \emph{homotopic} if $X\left(x,y,\mu\right)$ do not vanish at any point $\left(x,y\right)\in\partial D$ for all $\mu\in\left[0,1\right]$.

The following property is given in \cite{MR1175631}.
\begin{proposition}\label{pr1}
	Let $D\subset\mathbb{R}^2$ be a closed bounded region. If vector fields $X_0\left(x,y\right)$ and $X_1\left(x,y\right)$ are homotopic on $\partial D$, then $i_{X_0}\left(\partial D\right)=i_{X_1}\left(\partial D\right)$.
\end{proposition}

\begin{lemma}\label{le8}
Assume that the polynomial map  $F=\left(f\left(\bf{x}\right),g\left(\bf{x}\right)\right):\mathbb{R}^2\rightarrow \mathbb{R}^2$ satisfies $\det DF\left(\bf{x}\right)\neq0$ for all $\mathbf{x}=\left(x,y\right)\in\mathbb{R}^2$. Let $ B_r=\{\mathbf{x}\in\mathbb{R}^2:\lVert \mathbf{x}\rVert_2<r\}$ and $\mathbb{S}^1_r=\partial B_r$ with $r>0$. If $F$ has at least two zeros in $B_r$ and is nonvanishing on $\mathbb{S}^1_r$, then the vector field
\begin{equation}\label{eq34}
	U(\mathbf{x})=DF(\mathbf{x})^{-1}F(\mathbf{x})
\end{equation}
has a tangency to $\mathbb{S}^1_r$.
\end{lemma}

\begin{proof}
It suffices to prove that  there exists  $\mathbf{x}_0\in \mathbb{S}^1_r$ such that $U(\mathbf{x}_0)\ne \mathbf{0}$ and $\langle \mathbf{x}_0,U(\mathbf{x}_0)\rangle=0$.

Since $\det DF\left(\bf{x}\right)\neq0$ for all $\mathbf{x}\in\mathbb{R}^2$, by the inverse
function theorem, the real zeros of $F$ are isolated. Thus, the real zeros of $F$ are finite in $\overline B_r$. Let $n$ be number of zeros of $F$  in $\overline B_r$. Then, $n\geq2$.

Suppose that $\langle \mathbf{x},U(\mathbf{x})\rangle\neq0$ for all  $\mathbf{x}\in \mathbb{S}^1_r$. Since $\mathbb{S}^1_r$ is connected and compact, $\langle \mathbf{x},U(\mathbf{x})\rangle$ does not change sign on $\mathbf{x}\in \mathbb{S}^1_r$. We may choose $\sigma\in\{-1,1\}$ such that $\sigma\langle \mathbf{x},U(\mathbf{x})\rangle>0$ for all  $\mathbf{x}\in \mathbb{S}^1_r$. We define  a continuous deformation from the vector field $X_1\left(\mathbf{x}\right)=\mathbf{x}$
to $X_0\left(\mathbf{x}\right)=\sigma U(\mathbf{x})$ by
\[X_\mu\left(\mathbf{x}\right)=(1-\mu)\sigma U(\mathbf{x})+\mu \mathbf{x},\quad \mu\in\left[0,1\right].\]
Since 
\[\langle \mathbf{x},X_\mu\left(\mathbf{x}\right)\rangle=(1-\mu)|\langle \mathbf{x},U(\mathbf{x})\rangle|+\mu r^2>0,\]
$X_\mu\left(\mathbf{x}\right)$ do not vanish at any point $\mathbf{x}\in \mathbb{S}^1_r$ for all $\mu\in\left[0,1\right]$. The vector fields $X_0\left(\mathbf{x}\right)$ and $X_1\left(\mathbf{x}\right)$ are homotopic. Clearly, the origin is the unique finite singular point of $X_1\left(\mathbf{x}\right)$, which is a node. By Proposition \ref{pr1}, we have 
\begin{align}\label{eq35}
i_{X_0}\left(\mathbb{S}^1_r\right)=i_{X_1}\left(\mathbb{S}^1_r\right)=1.
\end{align}
The singular points of the vector field $X_0\left(\mathbf{x}\right)$ are exactly the zeros of $F$.  Let $q$ be a singular point of $X_0\left(\mathbf{x}\right)$. Then, $F\left(q\right)=\mathbf{0}$. Since 
\[DX_0\left(\mathbf{x}\right)|_{\mathbf{x}=q}=D\sigma U(\mathbf{x})|_{\mathbf{x}=q}=\sigma DF(q)^{-1}DF(q)=\sigma I,\]
the singular point $q$ is a node. Thus, $i_{X_0}\left(\mathbb{S}^1_r\right)=n\geq2$,  which contradicts equation \eqref{eq35}. This lemma holds.

\end{proof}

\begin{lemma}\label{le9}
	Assume that the polynomial map $F=(f(\mathbf{x}),g(\mathbf{x}))\colon\mathbb{R}^2\to\mathbb{R}^2$ satisfies $\det DF(\mathbf{x})\neq 0$ for all $\mathbf{x}=\left(x,y\right)\in\mathbb{R}^2$. Let $\mathbf{e}\in\mathbb{R}^2$ be a unit vector, $B_r=\{\mathbf{x}\in\mathbb{R}^2 : \|\mathbf{x}\|_2<r\}$, and $\mathbb{S}^1_r=\partial B_r$ for some $r>0$. Define $\gamma(\theta)=(r\cos\theta,r\sin\theta)$ and $Q(\theta)=\det\big(\mathbf{e}, F\left(\gamma(\theta)\right)\big)$. If $F$ has $l$ distinct zeros $q_1,\dots,q_l$ in $B_r$, then $Q(\theta)$ is not identically zero and has at least $2l$ distinct zeros on the circle $\mathbb{S}^1_r$. 
\end{lemma}

\begin{proof}
For each  zero $q_j$, we consider the initial value problem for the following smooth differential equation
\begin{align}\label{eq36}
&\dot{\mathbf{x}}=DF\left(\mathbf{x}\right)^{-1}\mathbf{e},\quad \mathbf{x}\left(0\right)=q_j.
\end{align}
Let $\mathbf{x}_j(t)$ be the maximal solution of \eqref{eq36}.  Since
\[\dfrac{d}{dt}F\left(\mathbf{x}_j(t)\right)=\mathbf{e},\]
we have 
\begin{align}\label{eq37}
F\left(\mathbf{x}_j(t)\right)=t\mathbf{e}.
\end{align}

We claim that $\mathbf{x}_j\left(t\right)$ reaches the circle $\mathbb{S}^1_r$ in finite positive and negative time. Let 
\begin{align}\label{eq41}
M=\max_{\mathbf{x}\in\overline B_r}\|F\left(\mathbf{x}\right)\|_2.
\end{align}
Suppose that  $\mathbf{x}_j\left(t\right)$ remains in the compact set $\overline B_r$ in positive time. 
By the continuation theorem for smooth ordinary differential equations, the solution $\mathbf{x}_j\left(t\right)$ is defined for $t\in\left(0,+\infty\right)$. By equation \eqref{eq41}, we get  $\|F\left(\mathbf{x}_j(t)\right)\|_2=\|t\mathbf{e}\|_2=|t|\leq M$, a contradiction. In negative time, we have the same argument.  This proves the claim.

Let $t_j^+>0$ and $t_j^-<0$ be the finite positive and negative times at which $\mathbf{x}_j\left(t\right)$ reaches the circle $\mathbb{S}^1_r$,  respectively. Since 
\[F\left(\mathbf{x}_j(t_j^\pm)\right)=t_j^\pm\mathbf{e},\]
the two contact points $\mathbf{x}_j(t_j^+)$ and $\mathbf{x}_j(t_j^-)$ are distinct, and both satisfy $\det\left(\mathbf{e},F\left(\mathbf{x}_j(t_j^\pm)\right)\right)=0$. Let $\mathbf{x}_i\left(t\right)$ be the solution of \eqref{eq36} with initial condition $\mathbf{x}_i\left(0\right)=q_i\neq q_j$. If the contact points of $\mathbf{x}_j\left(t\right)$ and $\mathbf{x}_i\left(t\right)$ coincide on the circle  $\mathbb{S}^1_r$, then their time parameters coincide by equation \eqref{eq37}. By existence and uniqueness theorem, the solutions $\mathbf{x}_j\left(t\right)$ and $\mathbf{x}_i\left(t\right)$
can be continued back to time zero, which contradicts the initial condition $q_i\neq q_j$. So, 	$Q(\theta)$ has at least $2l$ distinct zeros on the circle $\mathbb{S}^1_r$.

Suppose that $Q(\theta)\equiv0$ for all  $\theta \in\left[0,2\pi\right]$. Then, $F(\gamma(\theta))=a\left(\theta\right) \mathbf{e}$, where $a\left(\theta\right) $ is  a smooth periodic real function with $\theta \in\left[0,2\pi\right]$. This implies that $a\left(\theta\right)$ has an extremum at  $\theta_*$. At $\theta_*$, we get 
\[DF(\gamma(\theta_*))\gamma'(\theta_*)=a'\left(\theta_*\right)\mathbf{e}=\mathbf{0}.\]
This contradicts $\det DF(\mathbf{x})\neq 0$. Hence $Q(\theta)\not\equiv0$.
\end{proof}

\begin{lemma}\label{le10}
Let $P\left(x,y\right)\in\mathbb{R}\left[x,y\right]$  with $\deg P=d$. If the real trigonometric polynomial 
\[P\left(\theta\right)=P(r\cos\theta, r\sin\theta)\not\equiv0,\]
then $P\left(\theta\right)$ has at most $2d$ zeros on the circle $\mathbb{S}^1_r$, counted with multiplicity.
\end{lemma}

\begin{proof}
Let $u=\tan \theta/2$ with $\theta \in\left(-\pi,\pi\right)$.  Then
\[\cos\theta =\dfrac{1-u^2}{1+u^2},\quad \sin \theta =\dfrac{2u}{1+u^2}.\]
The real trigonometric polynomial $P\left(\theta\right)$ can be writen as
\begin{align}\label{eq40}
&P=\dfrac{\widetilde{P}\left(u\right)}{\left(1+u^2\right)^d},
\end{align}
where $\widetilde{P}\left(u\right)$  is a nonzero real polynomial in the variable $u$ with $\deg \widetilde{P}\leq2d$. 

Let $l=\deg \widetilde{P}$ and $a_l\neq0$ be 
leading coefficient of $\widetilde{P}$.  Since the
denominator $(1+u^2)^d$  is positive,  the zeros of  $P\left(\theta\right)$ on $\theta \in\left(-\pi,\pi\right)$ have total multiplicity at most $l$. We also need to consider for the multiplicity of  $\theta=\pi$. Note that $u\rightarrow\infty$ as $\theta\rightarrow\pi$. Let $v=1/u$. Then $v=0$ as $u\rightarrow\infty$. The equation \eqref{eq40} becomes
\[
P
=v^{2d-l}\,
\frac{\widetilde P_1(v)}{(1+v^2)^d},
\]
where $\widetilde P_1(v)=v^l\widetilde P(1/v)$ is a polynomial in the variable $v$ with $\widetilde P_1(0)=a_l\neq0$.  So, the multiplicity of  $v=0$ is $2d-l$. Then,  the zeros of  $P\left(\theta\right)$ on $\theta \in(-\pi,\pi]$ have total multiplicity at most $l+2d-l=2d$. 
\end{proof}

\begin{proof}[\bf{Proof of Theorem \ref{th23}}]
By Lemma \ref{pr-1}, it suffices to estimate the number of distinct zeros of $F\left(\mathbf{x}\right)$. For the set $\mathcal{S}_d\neq\varnothing$, we have $d\geq2$. Without loss of generality, we can assume that $F\left(\bf{x}\right)\in\mathcal{S}_d$ has at least two distinct zeros. 
 
 Let $q_1,q_2,\dots,q_l$ be distinct zeros of $F\left(\mathbf{x}\right)$ with $l\geq2$. We may choose a disk  $B_r$ containing zeros $q_1,q_2,\dots,q_l$, such that $F\ne0$ on $\mathbb{S}^1_r$.
	
By Lemma \ref{le8}, the vector field $U(\mathbf{x})=DF(\mathbf{x})^{-1}F(\mathbf{x})$ has a tangency
at some $\mathbf{x}_0\in \mathbb{S}^1_r$, that is, $\langle \mathbf{x}_0,U(\mathbf{x}_0)\rangle=0$. Let
\[\mathbf{e}=\dfrac{F\left(\mathbf{x}_0\right)}{\|F(\mathbf{x}_0)\|_2},\;\gamma(\theta)=(r\cos\theta,r\sin\theta)\;\text{and}\;	Q(\theta)=\det\big(\mathbf{e}, F(\gamma(\theta))\big).\]
There exists  $\theta_0$ such that $\gamma(\theta_0)=\mathbf{x}_0$. 

We claim that $\theta_0$ is a zero of $Q\left(\theta\right)$ of multiplicity at least two. It is easy to prove that $Q\left(\theta_0\right)=0$. Since $F\left(\mathbf{x}_0\right)=DF\left(\mathbf{x}_0\right)U\left(\mathbf{x}_0\right)$, we obtain that
\begin{align*}
Q'\left(\theta_0\right)&=\dfrac{\det\big(F\left(\mathbf{x}_0\right), DF\left(\gamma(\theta_0)\right)\gamma'(\theta_0)\big)}{\|F(\mathbf{x}_0)\|_2},\\
&=\dfrac{\det\big(F\left(\mathbf{x}_0\right), DF\left(\mathbf{x}_0\right)J\mathbf{x}_0\big)}{\|F(\mathbf{x}_0)\|_2}\\
&=\dfrac{\det DF\left(\mathbf{x}_0\right)\det\big(U\left(\mathbf{x}_0\right),J\mathbf{x}_0\big)}{\| F(\mathbf{x}_0)\|_2}\\
&=\dfrac{\det DF\left(\mathbf{x}_0\right)\langle \mathbf{x}_0,U(\mathbf{x}_0)\rangle}{ \|F(\mathbf{x}_0)\|_2}=0.
\end{align*}
This proves the claim.

By Lemma \ref{le9}, $Q\left(\theta\right)$ has at least $2l$ distinct zeros on the circle $\mathbb{S}^1_r$. Thus, the total multiplicity all zeros of $Q\left(\theta\right)$ on $\mathbb{S}^1_r$ is at least $2l+1$. Together with Lemma \ref{le10}, we have $2l+1\leq2d$, that is, 
\[l\leq d-1.\]
This completes the proof of Theorem \ref{th23}.

\end{proof}

 \section*{Acknowledgments}
The first author is partially supported by the  National Natural Science Foundation of China (Grant no. 12571192). The second author is partially supported by the National Natural Science Foundation of China (Grant no. 12401205 and Grant no. 12371182), the Guangdong Basic and Applied Basic Research Foundation (Grant no. 2023A1515110430), the Science and Technology Planning Project of Guangzhou (Grant no. 2025A04J3404), the China Postdoctoral Science Foundation (Grant no. 2025M773097), the Postdoctoral Fellowship Program (Grade C) of China Postdoctoral Science Foundation (Grant no. GZC20230970).


\end{document}